\documentclass[12pt]{article}
\usepackage[a4paper,margin=1in]{geometry}
\usepackage{amssymb}
\usepackage{amsmath}
\usepackage{amsfonts}
\usepackage{amsthm}
\usepackage{color}
\usepackage{float}
\usepackage[all]{xy}
\usepackage{scalerel}
\usepackage{mathabx}
\usepackage{delimset}
\usepackage{mathtools}

\newtheorem{theorem}{Theorem}
\newtheorem{lemma}{Lemma}
\newtheorem{definition}{Definition}
\newtheorem{proposition}{Proposition}
\newtheorem{corollary}{Corollary}
\newtheorem{example}{Example}

\newtheorem{remark}{Remark}

\begin{document}

\title{\textbf{A Two-Parameter Cyclotomic Calculus of Order Three on Primitive Cube Roots of Unity}}
\author{Ronald Orozco}
\newcommand{\Addresses}{{
  \bigskip
  \footnotesize

  \textit{E-mail address}, R.~Orozco: \texttt{rj.orozco@uniandes.edu.co}
  
}}

\maketitle

\begin{abstract}
We construct a third-order \((p,q)\)-\(\omega \)-calculus governed by the primitive cube roots of unity \(\{1, \omega, \omega^2\}\). Within the spectral framework of linear recurrence calculi, the \((p,q)\)-\(\omega \)-numbers \({}_\omega[n]_{p,q} = (1 + \omega p^n + \omega^2 q^n)/(1 + \omega p + \omega^2 q)\) form a two-sided Ward-type recurrence sequence of order three with characteristic roots \((1, p, q)\) and \(\mathbb{Z}_{3}\)-symmetric Binet weights. We introduce the corresponding \(\omega \)-Binet operator \(\mathcal{B}_{\omega }\) and normalized \(\omega \)-differential operator \({}_{\omega }D_{p,q}\), establish their Heisenberg--Weyl commutation relations, and derive three equivalent spectral Leibniz product rules characterized by single-channel defects. Unlike standard \((p,q)\)-calculus, our normalization avoids diagonal singularities along \(p = q\), embedding Jackson's \(q\)-calculus directly without limiting procedures and recovering ordinary differentiation as \((p,q) \to (1,1)\). Furthermore, we construct a triad of \(\omega \)-exponential functions solving three proportional-delay multi-pantograph equations, develop order-three \(\omega \)-hyperbolic and \(\omega \)-trigonometric functions with \(3\times 3\) circulant determinant identities, define a convergent definite \(\omega \)-Jackson integral on two-dimensional contracting lattices with a Fundamental Theorem of \(\omega \)-Calculus, and establish two-center \((a,b)\) \((p,q)\)-\(\omega \)-Taylor expansion and remainder theorems along cyclotomic spiral orbits in \(\mathbb{C}\).
\end{abstract}


\section{Introduction}

The \((p,q)\)-calculus, originally introduced as a two-parameter generalization of Jackson's \(q\)-calculus \cite{ChakrabartiJagannathan1991,Jackson1908, Jackson1910, JagannathanRao2006, KacCheung2002,Sadjang2018}, has found extensive applications in quantum algebras, combinatorics, special functions, and functional-difference equations. In the standard \((p,q)\)-theory, the differential operator
\(D_{p,q}f(x)=\frac{f(px)-f(qx)}{(p-q)x}\)
is built upon the second-order cyclotomic signs \((1, -1)\) associated with the square roots of unity, pairing two dilated states \(f(px)\) and \(f(qx)\). While effective for second-order linear recurrences and \((\sigma,\tau)\)-derivations, this two-point architecture exhibits structural limitations when extended to higher-order dynamics.
In this paper, we develop a third-order \((p,q)\)-\(\omega \)-calculus governed by the primitive cube roots of unity \(\{1, \omega, \omega^2\}\), where \(\omega = e^{2\pi i/3}\). By replacing the two-point difference quotient with a three-point cyclotomic combination of \(f(x)\), \(f(px)\), and \(f(qx)\) normalized by \(C := 1 + \omega p + \omega^2 q \neq 0\), we obtain a \(\mathbb{Z}_{3}\)-symmetric differential operator \({}_{\omega }D_{p,q}\) rooted in the spectral calculus for linear recurrence sequences \cite{OrozcoSpectral2026,Ward1936}.
\subsection*{Motivation and Advantages over Classical \(q\)- and \((p,q)\)-Calculi}
Beyond serving as a formal generalization, the \((p,q)\)-\(\omega \)-calculus resolves three structural limitations of the classical \(q\)- and \((p,q)\)-theories:
\begin{enumerate}
\item \textbf{Non-singular reduction to \(p = q\):} In standard \((p,q)\)-calculus, the denominator \((p-q)x\) becomes singular along the diagonal \(p = q\), requiring a limiting procedure to recover Jackson's \(q\)-derivative. In contrast, our normalization factor \((1 + \omega p + \omega^2 q)x\) reduces to \((1-q)x \neq 0\) whenever \(p = q \neq 1\), embedding classical \(q\)-calculus directly inside the theory without singularities while recovering ordinary differentiation as \((p,q) \to (1,1)\).
\item \(\textbf{Three-term\ multi-pantograph\ dynamics:}\) While \(D_{p,q}\) compares only two dilated states \(f(px)\) and \(f(qx)\), the operator \({}_{\omega }D_{p,q}\) couples the present state \(f(x)\) with two independent proportional delays \(f(px)\) and \(f(qx)\) via \(\mathbb{Z}_{3}\)-symmetry. This yields a triad of \(\omega \)-exponential functions solving three distinct proportional-delay multi-pantograph equations.
\item \textbf{Two-center spiral interpolation in \(\mathbb{C}\):} Classical \(q\)-Taylor formulas approximate functions along a one-dimensional geometric ray \(\{q^k a\}_{k \geq 0}\) holding on at a single center \(a\). Our two-point \((p,q)\)-\(\omega \)-Taylor theorem expands polynomials and smooth functions on the two-dimensional cyclotomic orbit \(\xi_k(a,b) = -\omega p^k a - \omega^2 q^k b\), which traces a self-similar spiral trajectory of equilateral triangles in \(\mathbb{C}\) governed by two independent centers \((a,b)\) and two contraction rates \((p,q)\).
\end{enumerate}

\subsection*{Organization of the Paper}

The paper is organized as follows. In Section~2, we introduce the $(p,q)$-$\omega$-numbers ${}_\omega[n]_{p,q}$ as a two-sided Ward-type recurrence sequence of order three and determine their exact Binet data. Section~3 defines the bivariate $(p,q)$-$\omega$-shifted factorials. In Section~4, we construct the $\omega$-Binet operator $\mathcal{B}_\omega$ and the normalized $\omega$-differential operator ${}_\omega D_{p,q}$, establish their Heisenberg--Weyl commutation relations, derive three equivalent spectral Leibniz product rules with single-channel defects, and prove the formal $\omega$-Taylor theorem at the origin. Section~5 introduces the triad of $\omega$-exponential functions and proves that they solve three proportional-delay multi-pantograph equations. In Section~6, we develop the order-three $\omega$-hyperbolic and $\omega$-trigonometric functions (generalized Olivier functions), establishing their multisection formulas, cyclic derivatives, and $3 \times 3$ circulant determinant identities. Section~7 defines the definite $\omega$-Jackson integral on two-dimensional contracting lattices and proves the Fundamental Theorem of $\omega$-Calculus. In Section~8, we establish the two-center $(a,b)$ $(p,q)$-$\omega$-Taylor expansion and remainder theorems together with illustrative examples. Section~9 analyzes the intrinsic complex geometry of the theory, including the parameter convergence ellipse, triangular stencils, and equilateral spiral orbits. Finally, Section~10 summarizes our results in contrast with rigid third-order calculi and outlines open directions.

\section{On the $\omega$-Numbers and Their Binet Representation}

Throughout this work, let $i = \sqrt{-1}$ and denote by $\omega$ and $\omega^2$ the primitive cube roots of unity:
\[
\omega = \frac{-1 + \sqrt{3}i}{2}, \qquad \omega^2 = \frac{-1 - \sqrt{3}i}{2},
\]
which satisfy $\omega^3 = 1$ and $1 + \omega + \omega^2 = 0$. Assume $p, q \in \mathbb{C}^\times$ are nonzero parameters such that $1, p, q$ are pairwise distinct and
\[
C := 1 + \omega p + \omega^2 q \neq 0.
\]

\begin{definition}
For $n \in \mathbb{Z}$, the $(p,q)$-$\omega$-analogue of $n$ is defined by
\begin{equation}
{}_\omega[n]_{p,q} = \frac{1 + \omega p^n + \omega^2 q^n}{1 + \omega p + \omega^2 q}.
\end{equation}
\end{definition}

In particular, ${}_\omega[0]_{p,q} = \frac{1 + \omega + \omega^2}{C} = 0$ and ${}_\omega[1]_{p,q} = 1$. Moreover, taking the limit as $(p,q) \to (1,1)$ along paths where $1 + \omega p + \omega^2 q \neq 0$, we recover the ordinary integers:
\begin{equation}
\lim_{(p,q) \to (1,1)} {}_\omega[n]_{p,q} = \lim_{(p,q) \to (1,1)} \frac{1 + \omega p^n + \omega^2 q^n}{1 + \omega p + \omega^2 q} = n.
\end{equation}

In the framework of the spectral calculus for linear recurrence sequences \cite{OrozcoSpectral2026}, the two-sided sequence $U_n = {}_\omega[n]_{p,q}$ ($n \in \mathbb{Z}$) is completely determined by its Binet data.

\begin{proposition}[Binet Data and Third-Order Recurrence]
Assume $1, p, q \in \mathbb{C}^\times$ are pairwise distinct and $C = 1 + \omega p + \omega^2 q \neq 0$. Then the sequence $U_n = {}_\omega[n]_{p,q}$ ($n \in \mathbb{Z}$) is a two-sided linear recurrence sequence of order $3$ with simple spectrum, characterized by:
\begin{enumerate}
    \item \textbf{Recurrence relation:} For all $n \in \mathbb{Z}$,
    \begin{equation}
    {}_\omega[n+3]_{p,q} = (p + q + 1)\,{}_\omega[n+2]_{p,q} - (pq + p + q)\,{}_\omega[n+1]_{p,q} + pq\,{}_\omega[n]_{p,q},
    \end{equation}
    with initial values ${}_\omega[0]_{p,q} = 0$, ${}_\omega[1]_{p,q} = 1$, and ${}_\omega[2]_{p,q} = \frac{1 + \omega p^2 + \omega^2 q^2}{1 + \omega p + \omega^2 q}$.
    \item \textbf{Characteristic polynomial and spectrum:} Its characteristic polynomial splits over $\mathbb{C}$ into distinct nonzero roots $(\lambda_1, \lambda_2, \lambda_3) = (1, p, q)$:
    \begin{equation}
    P(t) = (t - 1)(t - p)(t - q) = t^3 - (p + q + 1)t^2 + (pq + p + q)t - pq.
    \end{equation}
    \item \textbf{Binet representation:} For all $n \in \mathbb{Z}$,
    \begin{equation}
    {}_\omega[n]_{p,q} = \sum_{j=1}^{3} A_j \lambda_j^n,
    \end{equation}
    where the unique Binet coefficients $(A_1, A_2, A_3)$ are given by
    \begin{equation}
    A_1 = \frac{1}{1 + \omega p + \omega^2 q}, \qquad A_2 = \frac{\omega}{1 + \omega p + \omega^2 q}, \qquad A_3 = \frac{\omega^2}{1 + \omega p + \omega^2 q}.
    \end{equation}
\end{enumerate}
\end{proposition}

\begin{proof}
Since $1, p, q$ are pairwise distinct and nonzero, the geometric sequences $\{1^n, p^n, q^n\}_{n \in \mathbb{Z}}$ form a basis for the solution space of the third-order homogeneous recurrence with characteristic polynomial $P(t) = (t-1)(t-p)(t-q)$. By Definition 1,
\[
{}_\omega[n]_{p,q} = \frac{1}{C} \cdot 1^n + \frac{\omega}{C} \cdot p^n + \frac{\omega^2}{C} \cdot q^n = \sum_{j=1}^{3} A_j \lambda_j^n,
\]
which proves (2) and (3), and by linearity immediately implies the recurrence relation (1) for all $n \in \mathbb{Z}$. Uniqueness of the Binet coefficients follows from the invertibility of the $3 \times 3$ Vandermonde matrix $V(1, p, q)$ with determinant $(p-1)(q-1)(q-p) \neq 0$ \cite[Theorem 2.1]{OrozcoSpectral2026}.
\end{proof}

\begin{remark}[Ward Regime and Regularity]
In the terminology of \cite[Definition 2.6]{OrozcoSpectral2026}, the sequence $U_n = {}_\omega[n]_{p,q}$ is of \emph{Ward type} because $U_0 = \sum_{j=1}^3 A_j = \frac{1 + \omega + \omega^2}{C} = 0$, and it satisfies $U_1 = 1$. Consequently, the associated differential operator ${}_\omega D_{p,q}$ preserves the polynomial ring $\mathbb{C}[x]$. Furthermore, $U$ is \emph{classical Ward} (i.e., ${}_\omega[n]_{p,q} \neq 0$ for all $n \geq 1$) whenever $1 + \omega p^n + \omega^2 q^n \neq 0$ for every integer $n \geq 1$ (for instance, whenever $|p| \neq 1$ or $|q| \neq 1$ with $|p| \neq |q|$, or when $p, q \in (0,1)$ with $p \neq q$). Under this condition, ${}_\omega[n]_{p,q}! \neq 0$ for all $n \geq 0$ and the $\omega$-Taylor expansion holds on $\mathbb{C}[[x]]$.
\end{remark}

\section{The $\omega$-Shifted Factorial}

\begin{definition}
For $a, b \in \mathbb{C}$ and $n \in \mathbb{N}_0$, the $(p,q)$-$\omega$-shifted factorial is defined by
\begin{equation}
{}_\omega((a,b);(p,q))_n = \begin{cases} 
1, & \text{if } n = 0, \\[4pt]
\displaystyle\prod_{k=0}^{n-1} (1 + \omega p^k a + \omega^2 q^k b), & \text{if } n \geq 1.
\end{cases}
\end{equation}
For brevity, we write ${}_\omega(p;q)_n := {}_\omega((p,q);(p,q))_n = \prod_{k=1}^{n} (1 + \omega p^k + \omega^2 q^k)$, and we define the normalized $\omega$-factorial by
\begin{equation}
{}_\omega[n]_{p,q}! = \prod_{k=1}^{n} {}_\omega[k]_{p,q} = \frac{{}_\omega(p;q)_n}{(1 + \omega p + \omega^2 q)^n}, \qquad {}_\omega[0]_{p,q}! = 1.
\end{equation}
\end{definition}

\section{The $\omega$-Binet Operator, Commutation Relations, and $\omega$-Taylor Formula}

Let $\mathcal{L} = \mathbb{C}[x, x^{-1}]$ be the algebra of Laurent polynomials, and denote by $T_\lambda f(x) = f(\lambda x)$ ($\lambda \in \mathbb{C}^\times$) the dilation automorphism and by $M_x f(x) = x f(x)$ the multiplication operator. Following the spectral construction in \cite[Definition 2.3]{OrozcoSpectral2026} and using the Binet data $(\lambda_1, \lambda_2, \lambda_3) = (1, p, q)$ and $(A_1, A_2, A_3) = C^{-1}(1, \omega, \omega^2)$ established in Section 2, we define the $\omega$-Binet operator and the normalized $\omega$-differential operator.

\begin{definition}
Assume $1, p, q \in \mathbb{C}^\times$ are pairwise distinct and $C = 1 + \omega p + \omega^2 q \neq 0$. The $(p,q)$-$\omega$-Binet operator $\mathcal{B}_\omega : \mathcal{L} \to \mathcal{L}$ is defined by
\begin{equation}
\mathcal{B}_\omega = \sum_{j=1}^{3} A_j T_{\lambda_j} = \frac{1}{1 + \omega p + \omega^2 q}\big(I + \omega T_p + \omega^2 T_q\big),
\end{equation}
and the normalized $(p,q)$-$\omega$-differential operator is defined by ${}_\omega D_{p,q} = x^{-1}\mathcal{B}_\omega$, that is,
\begin{equation}
{}_\omega D_{p,q} f(x) = \frac{f(x) + \omega f(px) + \omega^2 f(qx)}{(1 + \omega p + \omega^2 q)x}.
\end{equation}
\end{definition}

\begin{proposition}[Monomial Action, Polynomial Invariance, and Classical Limit]
The operators $\mathcal{B}_\omega$ and ${}_\omega D_{p,q}$ satisfy:
\begin{enumerate}
    \item \textbf{Monomial action:} For every $n \in \mathbb{Z}$,
    \begin{equation}
    \mathcal{B}_\omega x^n = {}_\omega[n]_{p,q}\,x^n, \qquad {}_\omega D_{p,q} x^n = {}_\omega[n]_{p,q}\,x^{n-1}.
    \end{equation}
    In particular, ${}_\omega D_{p,q} c = 0$ for any constant $c \in \mathbb{C}$, and ${}_\omega D_{p,q}(\mathbb{C}[x]) \subseteq \mathbb{C}[x]$ since $U_0 = {}_\omega[0]_{p,q} = 0$.
    \item \textbf{Iterates:} For $m \in \mathbb{N}_0$ and $n \in \mathbb{Z}$,
    \begin{equation}
    {}_\omega D_{p,q}^m x^n = \left(\prod_{i=0}^{m-1} {}_\omega[n-i]_{p,q}\right) x^{n-m}.
    \end{equation}
    In particular, for $0 \leq m \leq n$, ${}_\omega D_{p,q}^m x^n = \frac{{}_\omega[n]_{p,q}!}{{}_\omega[n-m]_{p,q}!}\,x^{n-m}$.
    \item \textbf{Classical limit:} If $f$ is differentiable at $x \neq 0$, then
    \begin{equation}
    \lim_{(p,q) \to (1,1)} {}_\omega D_{p,q} f(x) = f'(x),
    \end{equation}
    along parameters $(p,q)$ satisfying $1 + \omega p + \omega^2 q \neq 0$.
\end{enumerate}
\end{proposition}

\begin{proof}
Items (1) and (2) follow immediately from \cite[Theorem 2.4, Corollary 2.5, and Theorem 4.1]{OrozcoSpectral2026} applied to $U_n = {}_\omega[n]_{p,q}$. For (3), expanding $f(px) = f(x) + (p-1)xf'(x) + o(p-1)$ and $f(qx) = f(x) + (q-1)xf'(x) + o(q-1)$ as $(p,q) \to (1,1)$ and using $1 + \omega + \omega^2 = 0$, the numerator of ${}_\omega D_{p,q}f(x)$ becomes
\begin{align*}
&f(x) + \omega f(px) + \omega^2 f(qx) \\
&= \big(\omega(p-1) + \omega^2(q-1)\big)xf'(x) + o(|p-1|+|q-1|) = C x f'(x) + o(|p-1|+|q-1|).
\end{align*}
Dividing by $Cx$ and taking $(p,q) \to (1,1)$ gives $f'(x)$.
\end{proof}

\begin{proposition}[Heisenberg--Weyl Commutation Relations]
Let $\Delta U$ denote the forward difference sequence $(\Delta U)_n = {}_\omega[n+1]_{p,q} - {}_\omega[n]_{p,q}$. Then on $\mathcal{L}$,
\begin{equation}
[{}_\omega D_{p,q}, M_x] = {}_\omega D_{p,q} M_x - M_x\,{}_\omega D_{p,q} = \mathcal{B}_{\Delta U} = \frac{\omega(p-1)T_p + \omega^2(q-1)T_q}{1 + \omega p + \omega^2 q}.
\end{equation}
Equivalently, for every $f \in \mathcal{L}$,
\begin{equation}
{}_\omega D_{p,q}\big(x f(x)\big) - x\,{}_\omega D_{p,q}f(x) = \frac{\omega(p-1)f(px) + \omega^2(q-1)f(qx)}{1 + \omega p + \omega^2 q}.
\end{equation}
\end{proposition}

\begin{proof}
By \cite[Proposition 3.6]{OrozcoSpectral2026}, $[{}_\omega D_{p,q}, M_x] = \mathcal{B}_{\Delta U} = \sum_{j=1}^3 A_j(\lambda_j - 1)T_{\lambda_j}$. Substituting $(\lambda_1, \lambda_2, \lambda_3) = (1, p, q)$ and $(A_1, A_2, A_3) = C^{-1}(1, \omega, \omega^2)$, the $j=1$ term vanishes because $\lambda_1 - 1 = 0$, leaving $C^{-1}\big(\omega(p-1)T_p + \omega^2(q-1)T_q\big)$.
\end{proof}

\begin{theorem}[Spectral Leibniz Product Rule and Defect]
For all $f, g \in \mathcal{L}$, the operator ${}_\omega D_{p,q}$ satisfies the three equivalent spectral product rules:
\begin{align}
{}_\omega D_{p,q}(fg)(x) &= f(x)\,{}_\omega D_{p,q}g(x) + g(px)\,{}_\omega D_{p,q}f(x) + \mathcal{E}_{1,2}(f,g)(x), \\
{}_\omega D_{p,q}(fg)(x) &= f(x)\,{}_\omega D_{p,q}g(x) + g(qx)\,{}_\omega D_{p,q}f(x) + \mathcal{E}_{1,3}(f,g)(x), \\
{}_\omega D_{p,q}(fg)(x) &= f(px)\,{}_\omega D_{p,q}g(x) + g(qx)\,{}_\omega D_{p,q}f(x) + \mathcal{E}_{2,3}(f,g)(x),
\end{align}
where the respective single-channel Leibniz defects are given by
\begin{align}
\mathcal{E}_{1,2}(f,g)(x) &= \frac{\omega^2}{Cx}\big(f(qx)-f(x)\big)\big(g(qx)-g(px)\big), \\
\mathcal{E}_{1,3}(f,g)(x) &= \frac{\omega}{Cx}\big(f(px)-f(x)\big)\big(g(px)-g(qx)\big), \\
\mathcal{E}_{2,3}(f,g)(x) &= \frac{1}{Cx}\big(f(x)-f(px)\big)\big(g(x)-g(qx)\big).
\end{align}
\end{theorem}

\begin{proof}
Since $U_0 = {}_\omega[0]_{p,q} = 0$, the initial-value term vanishes. Applying the general third-order spectral product rule \cite[Theorem 5.1]{OrozcoSpectral2026} with distinct reference indices $r \neq s$ and residual channel $J_{r,s} = \{\ell\}$, we have
\[
{}_\omega D_{p,q}(fg) = T_{\lambda_r}f\,{}_\omega D_{p,q}g + T_{\lambda_s}g\,{}_\omega D_{p,q}f + \frac{A_\ell}{x}(T_{\lambda_\ell}f - T_{\lambda_r}f)(T_{\lambda_\ell}g - T_{\lambda_s}g).
\]
Evaluating this identity for $(r,s,\ell) \in \{(1,2,3), (1,3,2), (2,3,1)\}$ yields the three stated formulas.
\end{proof}

\begin{theorem}[$\omega$-Taylor Formula]
Assume $(p,q)$ lies in the classical Ward regime so that ${}_\omega[n]_{p,q} \neq 0$ for all $n \geq 1$. Then ${}_\omega D_{p,q}$ extends naturally to the formal power series ring $\mathbb{C}[[x]]$, and every $f \in \mathbb{C}[[x]]$ admits the unique $\omega$-Taylor expansion
\begin{equation}
f(x) = \sum_{n=0}^{\infty} \frac{({}_\omega D_{p,q}^n f)(0)}{{}_\omega[n]_{p,q}!}\,x^n.
\end{equation}
\end{theorem}

\begin{proof}
Since ${}_\omega[0]_{p,q} = 0$ and ${}_\omega[n]_{p,q} \neq 0$ for all $n \geq 1$, the sequence $U_n = {}_\omega[n]_{p,q}$ satisfies the classical Ward hypotheses of \cite[Definition 2.6]{OrozcoSpectral2026}. The result is then an immediate consequence of the general $U$-Taylor theorem \cite[Theorem 4.3]{OrozcoSpectral2026}.
\end{proof}

\section{The Triad of $\omega$-Exponential Functions and Pantograph Equations}

In the classical $(p,q)$-calculus, two dual exponential functions $e_{p,q}$ and $E_{p,q}$ arise from the two characteristic scaling parameters $p$ and $q$, each solving a distinct functional-difference equation of pantograph type \cite{Iserles1993}. In our third-order $(p,q)$-$\omega$-calculus, the operator ${}_\omega D_{p,q}$ involves the three scaling roots $(\lambda_1, \lambda_2, \lambda_3) = (1, p, q)$, giving rise to a triad of $\omega$-exponential functions.

\begin{definition}[Triad of $(p,q)$-$\omega$-Exponentials]
For $t \in \mathbb{C}$, the three $(p,q)$-$\omega$-exponential functions are defined by
\begin{align}
{}_\omega e^{(1)}_{p,q}(t) &= \sum_{n=0}^{\infty} \frac{t^n}{{}_\omega[n]_{p,q}!}, \\
{}_\omega e^{(2)}_{p,q}(t) &= \sum_{n=0}^{\infty} \frac{p^{\binom{n}{2}}\,t^n}{{}_\omega[n]_{p,q}!}, \\
{}_\omega e^{(3)}_{p,q}(t) &= \sum_{n=0}^{\infty} \frac{q^{\binom{n}{2}}\,t^n}{{}_\omega[n]_{p,q}!},
\end{align}
within their respective disks of convergence.
\end{definition}

Note that ${}_\omega e^{(2)}_{p,q}$ and ${}_\omega e^{(3)}_{p,q}$ correspond to rescaling the $\omega$-numbers by the second and third characteristic roots $p$ and $q$, respectively:
\[
\frac{{}_\omega[n]_{p,q}}{p^{n-1}} = \frac{p^{-n} + \omega + \omega^2 (q/p)^n}{p^{-1} + \omega + \omega^2 (q/p)}, \qquad \frac{{}_\omega[n]_{p,q}}{q^{n-1}} = \frac{q^{-n} + \omega (p/q)^n + \omega^2}{q^{-1} + \omega (p/q) + \omega^2}.
\]
In particular, when $p = q$, ${}_\omega e^{(1)}_{q,q}(t) = e_q(t)$ and ${}_\omega e^{(2)}_{q,q}(t) = {}_\omega e^{(3)}_{q,q}(t) = E_q(t)$ recover the two classical Jackson $q$-exponentials.

\begin{theorem}[Multi-Pantograph Equations for the $\omega$-Exponential Triad]
Let $\lambda \in \mathbb{C}$ and $C = 1 + \omega p + \omega^2 q \neq 0$. The three $\omega$-exponential functions satisfy the respective $\omega$-differential delay equations
\begin{align}
{}_\omega D_{p,q}\,{}_\omega e^{(1)}_{p,q}(\lambda x) &= \lambda\,{}_\omega e^{(1)}_{p,q}(\lambda x), \\
{}_\omega D_{p,q}\,{}_\omega e^{(2)}_{p,q}(\lambda x) &= \lambda\,{}_\omega e^{(2)}_{p,q}(\lambda p x), \\
{}_\omega D_{p,q}\,{}_\omega e^{(3)}_{p,q}(\lambda x) &= \lambda\,{}_\omega e^{(3)}_{p,q}(\lambda q x).
\end{align}
Equivalently, $y_j(x) = {}_\omega e^{(j)}_{p,q}(\lambda x)$ ($j = 1, 2, 3$) are the canonical power-series solutions (with $y_j(0) = 1$) to the three proportional-delay multi-pantograph equations
\begin{equation}
y_j(x) + \omega y_j(px) + \omega^2 y_j(qx) = \lambda(1 + \omega p + \omega^2 q)x\,y_j(\lambda_j x), \qquad \lambda_1 = 1,\ \lambda_2 = p,\ \lambda_3 = q.
\end{equation}
\end{theorem}

\begin{proof}
The identity for $j = 1$ follows directly from ${}_\omega D_{p,q} x^n = {}_\omega[n]_{p,q} x^{n-1}$ (see also \cite[Proposition 4.4]{OrozcoSpectral2026}). For $j = 2$, differentiating term-by-term and using $\binom{n}{2} = \binom{n-1}{2} + (n-1)$ gives
\[
{}_\omega D_{p,q}\,{}_\omega e^{(2)}_{p,q}(\lambda x) = \sum_{n=1}^{\infty} \frac{p^{\binom{n}{2}} \lambda^n \,{}_\omega[n]_{p,q}}{{}_\omega[n]_{p,q}!} x^{n-1} = \lambda \sum_{n=1}^{\infty} \frac{p^{\binom{n-1}{2}} \lambda^{n-1} (px)^{n-1}}{{}_\omega[n-1]_{p,q}!} = \lambda\,{}_\omega e^{(2)}_{p,q}(\lambda p x).
\]
The proof for $j = 3$ is identical upon replacing $p$ by $q$ in the exponent $\binom{n}{2}$. Multiplying both sides by $Cx$ yields the multi-pantograph form.
\end{proof}

\section{$\omega$-Trigonometric Functions of Order 3}

To construct trigonometric and hyperbolic functions of order $3$, we exploit the cyclic action of the primitive cube root of unity $\omega$ on the variable $t$ across the entire triad of $\omega$-exponential functions.

\begin{definition}
Let $(\lambda_1, \lambda_2, \lambda_3) = (1, p, q)$. For $r \in \{0, 1, 2\}$ and $j \in \{1, 2, 3\}$, the $(p,q)$-$\omega$-hyperbolic functions of order $3$ (generalized Olivier functions \cite{Olivier1827, Ungar1982}) associated with ${}_\omega e^{(j)}_{p,q}(t)$ are defined by
\begin{equation}
\mathcal{H}^{(r,j)}_{p,q}(t) = \sum_{k=0}^{\infty} \lambda_j^{\binom{3k+r}{2}} \frac{t^{3k+r}}{{}_\omega[3k+r]_{p,q}!},
\end{equation}
and the corresponding $(p,q)$-$\omega$-trigonometric functions of order $3$ are defined by
\begin{equation}
\mathcal{T}^{(r,j)}_{p,q}(t) = \sum_{k=0}^{\infty} (-1)^k \lambda_j^{\binom{3k+r}{2}} \frac{t^{3k+r}}{{}_\omega[3k+r]_{p,q}!}.
\end{equation}
For $j = 1$ ($\lambda_1 = 1$), we simply write $\mathcal{H}^{(r)}_{p,q}(t) := \mathcal{H}^{(r,1)}_{p,q}(t)$ and $\mathcal{T}^{(r)}_{p,q}(t) := \mathcal{T}^{(r,1)}_{p,q}(t)$.
\end{definition}

\begin{theorem}[Cyclotomic Decomposition and Circular Delay Derivatives]
Let $(\lambda_1, \lambda_2, \lambda_3) = (1, p, q)$. For every $j \in \{1, 2, 3\}$ and $r \in \{0, 1, 2\}$, the functions $\mathcal{H}^{(r,j)}_{p,q}(t)$ and $\mathcal{T}^{(r,j)}_{p,q}(t)$ satisfy the following properties:
\begin{enumerate}
    \item \textbf{Multisection formulas:}
    \begin{equation}
    \mathcal{H}^{(r,j)}_{p,q}(t) = \frac{1}{3}\Big({}_\omega e^{(j)}_{p,q}(t) + \omega^{-r}\,{}_\omega e^{(j)}_{p,q}(\omega t) + \omega^{-2r}\,{}_\omega e^{(j)}_{p,q}(\omega^2 t)\Big),
    \end{equation}
    and $\mathcal{T}^{(r,j)}_{p,q}(t) = e^{-i\pi r/3}\,\mathcal{H}^{(r,j)}_{p,q}(e^{i\pi/3}t)$.
    \item \textbf{Cyclic delay differentiation:}
    \begin{align*}
    {}_\omega D_{p,q} \mathcal{H}^{(0,j)}_{p,q}(t) &= \mathcal{H}^{(2,j)}_{p,q}(\lambda_j t), & {}_\omega D_{p,q} \mathcal{H}^{(1,j)}_{p,q}(t) &= \mathcal{H}^{(0,j)}_{p,q}(\lambda_j t), \\{}_\omega D_{p,q} \mathcal{H}^{(2,j)}_{p,q}(t) &= \mathcal{H}^{(1,j)}_{p,q}(\lambda_j t), \\
    {}_\omega D_{p,q} \mathcal{T}^{(0,j)}_{p,q}(t) &= -\mathcal{T}^{(2,j)}_{p,q}(\lambda_j t), & {}_\omega D_{p,q} \mathcal{T}^{(1,j)}_{p,q}(t) &= \mathcal{T}^{(0,j)}_{p,q}(\lambda_j t), \\ {}_\omega D_{p,q} \mathcal{T}^{(2,j)}_{p,q}(t) &= \mathcal{T}^{(1,j)}_{p,q}(\lambda_j t).
    \end{align*}
    In particular, $\mathcal{H}^{(r,j)}_{p,q}(t)$ and $\mathcal{T}^{(r,j)}_{p,q}(t)$ solve the third-order proportional-delay $\omega$-differential equations
    \begin{equation}
    {}_\omega D_{p,q}^3 y(t) = y(\lambda_j^3 t) \qquad \text{and} \qquad {}_\omega D_{p,q}^3 y(t) = -y(\lambda_j^3 t),
    \end{equation}
    respectively.
\end{enumerate}
\end{theorem}

\begin{proof}
For (1), expanding the right-hand side as a power series gives
\[
\frac{1}{3} \sum_{n=0}^{\infty} \lambda_j^{\binom{n}{2}} \frac{1 + \omega^{n-r} + \omega^{2(n-r)}}{{}_\omega[n]_{p,q}!} t^n.
\]
Since $1 + \omega^m + \omega^{2m} = 3$ if $m \equiv 0 \pmod 3$ and $0$ otherwise, only terms with $n = 3k + r$ survive, yielding $\mathcal{H}^{(r,j)}_{p,q}(t)$. The relation for $\mathcal{T}^{(r,j)}_{p,q}(t)$ follows directly from $(e^{i\pi/3})^{3k+r} = (-1)^k e^{i\pi r/3}$.

For (2), applying ${}_\omega D_{p,q}$ to the multisection identity and using Theorem~3 in the form ${}_\omega D_{p,q}\,{}_\omega e^{(j)}_{p,q}(\omega^m t) = \omega^m\,{}_\omega e^{(j)}_{p,q}(\omega^m \lambda_j t)$ ($m \in \{0, 1, 2\}$) gives
\[
{}_\omega D_{p,q} \mathcal{H}^{(r,j)}_{p,q}(t) = \frac{1}{3}\Big({}_\omega e^{(j)}_{p,q}(\lambda_j t) + \omega^{1-r}\,{}_\omega e^{(j)}_{p,q}(\omega \lambda_j t) + \omega^{2(1-r)}\,{}_\omega e^{(j)}_{p,q}(\omega^2 \lambda_j t)\Big) = \mathcal{H}^{(r-1 \bmod 3, j)}_{p,q}(\lambda_j t).
\]
Iterating ${}_\omega D_{p,q}$ three times shifts the index $r \mapsto r - 3 \equiv r \pmod 3$ and scales the argument by $\lambda_j^3$, giving ${}_\omega D_{p,q}^3 \mathcal{H}^{(r,j)}_{p,q}(t) = \mathcal{H}^{(r,j)}_{p,q}(\lambda_j^3 t)$. The identities for $\mathcal{T}^{(r,j)}_{p,q}(t)$ follow analogously upon replacing $t \mapsto e^{i\pi/3} t$.
\end{proof}

\begin{corollary}[Circulant Determinant Identity]
For each $j \in \{1, 2, 3\}$, the order-$3$ $\omega$-hyperbolic functions associated with ${}_\omega e^{(j)}_{p,q}(t)$ satisfy the $3 \times 3$ circulant determinant identity
\begin{equation}
\det \begin{pmatrix}
\mathcal{H}^{(0,j)}_{p,q}(t) & \mathcal{H}^{(2,j)}_{p,q}(t) & \mathcal{H}^{(1,j)}_{p,q}(t) \\
\mathcal{H}^{(1,j)}_{p,q}(t) & \mathcal{H}^{(0,j)}_{p,q}(t) & \mathcal{H}^{(2,j)}_{p,q}(t) \\
\mathcal{H}^{(2,j)}_{p,q}(t) & \mathcal{H}^{(1,j)}_{p,q}(t) & \mathcal{H}^{(0,j)}_{p,q}(t)
\end{pmatrix}
= {}_\omega e^{(j)}_{p,q}(t) \, {}_\omega e^{(j)}_{p,q}(\omega t) \, {}_\omega e^{(j)}_{p,q}(\omega^2 t).
\end{equation}
\end{corollary}

\begin{proof}
The eigenvalues of a $3 \times 3$ circulant matrix with first row $(c_0, c_2, c_1)$ are $\mu_m = c_0 + c_2 \omega^m + c_1 \omega^{2m} = c_0 + c_1 \omega^{-m} + c_2 \omega^{-2m}$ for $m = 0,1,2$. By the multisection formula in Theorem~4, $\mu_m = {}_\omega e^{(j)}_{p,q}(\omega^m t)$, and the determinant is the product $\mu_0 \mu_1 \mu_2$.
\end{proof}

\section{The Definite $\omega$-Jackson Integral}

To establish a rigorous theory of integration that avoids formal divergence and yields a Fundamental Theorem of Calculus, we define the definite $\omega$-integral on intervals $[0,a]$ via the geometric lattice $\{p^{n-k} q^k a : 0 \leq k \leq n\}$.

\begin{definition}
Assume $p, q \in \mathbb{C}$ satisfy $|p + \omega q| < 1$. For a function $f$ bounded on the convex hull of $\{p^{n-k} q^k a : 0 \leq k \leq n\}$, the definite $(p,q)$-$\omega$-Jackson integral on $[0,a]$ is defined by
\begin{equation}
\int_{0}^{a} f(x)\,{}_\omega d_{p,q}x = (1 + \omega p + \omega^2 q) a \sum_{n=0}^{\infty} (-\omega)^n \sum_{k=0}^{n} \binom{n}{k} p^{n-k} (\omega q)^k f(p^{n-k} q^k a),
\end{equation}
provided the series converges. For $a, b \in \mathbb{C}$, we define
\begin{equation}
\int_{a}^{b} f(x)\,{}_\omega d_{p,q}x = \int_{0}^{b} f(x)\,{}_\omega d_{p,q}x - \int_{0}^{a} f(x)\,{}_\omega d_{p,q}x.
\end{equation}
\end{definition}

\begin{remark}
Notice that when $\omega = -1$ (the second-order root of unity) and $q = 0$, the expression reduces to the classical Jackson $q$-integral. For $|p + \omega q| < 1$, if $|f(x)| \leq M$ on the lattice, then
\[
\left| \int_{0}^{a} f(x)\,{}_\omega d_{p,q}x \right| \leq |1 + \omega p + \omega^2 q| \, |a| M \sum_{n=0}^{\infty} |p + \omega q|^n = \frac{|1 + \omega p + \omega^2 q| \, |a| M}{1 - |p + \omega q|} < \infty,
\]
ensuring uniform and absolute convergence for all bounded functions.
\end{remark}

\begin{proposition}[Power Rule]
Let $\alpha \in \mathbb{C}$, $\alpha\neq-1$, be such that $|p^{\alpha+1} + \omega q^{\alpha+1}| < 1$. Then
\begin{equation}
\int_{0}^{a} x^{\alpha}\,{}_\omega d_{p,q}x = \frac{a^{\alpha+1}}{{}_\omega[\alpha+1]_{p,q}},
\end{equation}
where ${}_\omega[\alpha+1]_{p,q} = \frac{1 + \omega p^{\alpha+1} + \omega^2 q^{\alpha+1}}{1 + \omega p + \omega^2 q}$.
\end{proposition}

\begin{proof}
Substituting $f(x) = x^{\alpha}$ into the definition gives
\begin{align*}
\int_{0}^{a} x^{\alpha}\,{}_\omega d_{p,q}x &= (1 + \omega p + \omega^2 q) a^{\alpha+1} \sum_{n=0}^{\infty} (-\omega)^n \sum_{k=0}^{n} \binom{n}{k} (p^{\alpha+1})^{n-k} (\omega q^{\alpha+1})^k \\
&= (1 + \omega p + \omega^2 q) a^{\alpha+1} \sum_{n=0}^{\infty} \big(-\omega(p^{\alpha+1} + \omega q^{\alpha+1})\big)^n.
\end{align*}
Since $|\omega| = 1$ and $|p^{\alpha+1} + \omega q^{\alpha+1}| < 1$, the geometric series converges to $(1 + \omega p^{\alpha+1} + \omega^2 q^{\alpha+1})^{-1}$, which proves the formula.
\end{proof}
\begin{theorem}[Fundamental Theorem of $\omega$-Calculus]
Let $|p + \omega q| < 1$.
\begin{enumerate}
    \item If $f$ is bounded on the lattice $\{p^{n-k} q^k x : 0 \leq k \leq n\}$ and $F(x) = \int_{0}^{x} f(t)\,{}_\omega d_{p,q}t$, then
    \begin{equation}
    {}_\omega D_{p,q} F(x) = f(x).
    \end{equation}
    \item Conversely, assume $2 \max(|p|, |q|) < 1$. If $g$ is Lipschitz continuous at $0$ (i.e., $|g(x) - g(0)| \leq L |x|$ in a neighborhood of $0$) and ${}_\omega D_{p,q} g(x)$ is bounded on the lattice, then
    \begin{equation}
    \int_{a}^{b} {}_\omega D_{p,q} g(x)\,{}_\omega d_{p,q}x = g(b) - g(a).
    \end{equation}
\end{enumerate}
\end{theorem}

\begin{proof}
For (1), let $C = 1 + \omega p + \omega^2 q$. Computing the numerator of ${}_\omega D_{p,q} F(x)$, we separate the $n=0$ term from $F(x)$:
\[
F(x) = C x f(x) + C x \sum_{n=1}^{\infty} (-\omega)^n \sum_{k=0}^{n} \binom{n}{k} p^{n-k} (\omega q)^k f(p^{n-k} q^k x).
\]
On the other hand, using Pascal's identity $\binom{n}{k} = \binom{n-1}{k} + \binom{n-1}{k-1}$ for $n \geq 1$, we have
\begin{align*}
&\omega F(px) + \omega^2 F(qx)\\
&= C x \sum_{m=0}^{\infty} (-\omega)^m \sum_{k=0}^{m} \binom{m}{k} p^{m-k} (\omega q)^k \Big[ \omega p f(p^{m+1-k} q^k x) + \omega^2 q f(p^{m-k} q^{k+1} x) \Big] \\
&= -C x \sum_{n=1}^{\infty} (-\omega)^n \sum_{k=0}^{n} \left[ \binom{n-1}{k} + \binom{n-1}{k-1} \right] p^{n-k} (\omega q)^k f(p^{n-k} q^k x),
\end{align*}
where we reindexed $n = m + 1$ and used $\omega \cdot \omega^{m} = -(-\omega)^{m+1}$ and $\omega^2 q = -\omega \cdot (\omega q)$. Adding $F(x)$ and $\omega F(px) + \omega^2 F(qx)$ cancels all sums for $n \geq 1$, leaving $C x f(x)$. Dividing by $C x$ gives ${}_\omega D_{p,q} F(x) = f(x)$.

For (2), write $\tilde{g}(x) = g(x) - g(0)$, so that $\tilde{g}(0) = 0$ and ${}_\omega D_{p,q} g(x) = {}_\omega D_{p,q} \tilde{g}(x)$ (since ${}_\omega D_{p,q} g(0) = 0$). Substituting ${}_\omega D_{p,q} \tilde{g}(x) = \frac{\tilde{g}(x) + \omega \tilde{g}(px) + \omega^2 \tilde{g}(qx)}{C x}$ into $\int_{0}^{b} {}_\omega D_{p,q} \tilde{g}(x)\,{}_\omega d_{p,q}x$ yields a telescoping sum:
\[
\int_{0}^{b} {}_\omega D_{p,q} \tilde{g}(x)\,{}_\omega d_{p,q}x = \sum_{n=0}^{\infty} (-\omega)^n \sum_{k=0}^{n} \binom{n}{k} \Big[ \tilde{g}(p^{n-k} q^k b) + \omega \tilde{g}(p^{n+1-k} q^k b) + \omega^2 \tilde{g}(p^{n-k} q^{k+1} b) \Big].
\]
By the same Pascal reindexing, the $N$-th partial sum collapses to
\[
\tilde{g}(b) - (-\omega)^{N+1} \sum_{k=0}^{N+1} \binom{N+1}{k} \tilde{g}(p^{N+1-k} q^k b).
\]
Using the Lipschitz bound $|\tilde{g}(p^{N+1-k} q^k b)| \leq L |b| \big(\max(|p|,|q|)\big)^{N+1}$ for sufficiently large $N$, the remainder term is bounded in modulus by
\[
L |b| \sum_{k=0}^{N+1} \binom{N+1}{k} \big(\max(|p|,|q|)\big)^{N+1} = L |b| \big(2\max(|p|,|q|)\big)^{N+1} \xrightarrow{N \to \infty} 0,
\]
because $2\max(|p|,|q|) < 1$. Hence $\int_0^b {}_\omega D_{p,q} g(x)\,{}_\omega d_{p,q}x = \tilde{g}(b) = g(b) - g(0)$. Subtracting the integral over $[0,a]$ yields $g(b) - g(a)$.
\end{proof}

\section{Two-Point $(p,q)$-$\omega$-Taylor Theorems and Examples}

In classical $q$-calculus, Taylor expansions \cite{JingFan1995, KacCheung2002, Sadjang2018} around a point $a$ are built from the $q$-shifted binomial $(x - a)_q^n = \prod_{k=0}^{n-1}(x - q^k a)$, reflecting the two-point nature of Jackson's operator $D_q$. Since the $(p,q)$-$\omega$-differential operator ${}_\omega D_{p,q}$ combines three dilations $(x, px, qx)$ weighted by $(1, \omega, \omega^2)$, its natural polynomial Taylor basis is governed by two centers $(a, b) \in \mathbb{C}^2$ via the $\omega$-shifted factorial of Definition~2.

\begin{definition}[Two-Center $\omega$-Shifted Polynomials]\label{def_two-center}
For $a, b \in \mathbb{C}$ and $n \in \mathbb{N}_0$, the two-center $(p,q)$-$\omega$-shifted polynomial $P_n(x; a, b)$ is defined by
\begin{equation}
P_n(x; a, b) = \prod_{k=0}^{n-1} \big(x + \omega p^k a + \omega^2 q^k b\big), \qquad P_0(x; a, b) = 1.
\end{equation}
For $x \neq 0$, this homogenizes the $\omega$-shifted factorial via
\begin{equation}
P_n(x; a, b) = x^n \, {}_\omega\Big(\Big(\frac{a}{x}, \frac{b}{x}\Big); (p,q)\Big)_n.
\end{equation}
\end{definition}

The roots of $P_n(x; a, b)$ are the cyclotomic orbit points
\begin{equation}
\xi_k(a,b) := -\omega p^k a - \omega^2 q^k b, \qquad k = 0, 1, \dots, n-1.
\end{equation}
Along the diagonal $a = b$, we have $\xi_0(a,a) = -(\omega + \omega^2)a = a$, so $P_1(x; a, a) = x - a$ and $\lim_{(p,q) \to (1,1)} P_n(x; a, a) = (x - a)^n$.

\begin{lemma}[Triangularity on the Orbit]
For all $m, n \in \mathbb{N}_0$ and any $a, b \in \mathbb{C}$, \[P_n\big(\xi_m(a,b); a, b\big) = 0\] whenever $0 \leq m < n$. Consequently, if the orbit points $\{\xi_m(a,b)\}_{m=0}^{N}$ are pairwise distinct, then $\{P_n(x; a, b)\}_{n=0}^{N}$ forms a basis for the space $\mathbb{C}_N[x]$ of polynomials of degree at most $N$.
\end{lemma}

\begin{proof}
For $0 \leq m < n$, the $k = m$ factor of $P_n(x; a, b)$ is $x - \xi_m(a,b)$, which vanishes at $x = \xi_m(a,b)$. Since $\deg P_n(x; a, b) = n$, the polynomials $\{P_0, P_1, \dots, P_N\}$ are linearly independent and span $\mathbb{C}_N[x]$.
\end{proof}

\begin{theorem}[Two-Point $(p,q)$-$\omega$-Taylor Theorem]\label{theo_two-center}
Let $a, b \in \mathbb{C}$ be such that the orbit points $\xi_k = -\omega p^k a - \omega^2 q^k b$ ($k = 0, 1, \dots, N$) are pairwise distinct. Every polynomial $f \in \mathbb{C}_N[x]$ admits the unique two-center $\omega$-Taylor expansion
\begin{equation}
f(x) = \sum_{n=0}^{N} c_n(a,b)\,P_n(x; a, b) = \sum_{n=0}^{N} c_n(a,b)\,x^n\,{}_\omega\Big(\Big(\frac{a}{x}, \frac{b}{x}\Big); (p,q)\Big)_n,
\end{equation}
where the coefficients $c_n(a,b)$ coincide with the $n$-th divided differences $f[\xi_0, \xi_1, \dots, \xi_n]$, determined recursively by
\begin{equation}
c_0(a,b) = f(\xi_0), \qquad c_n(a,b) = \frac{f(\xi_n) - \sum_{k=0}^{n-1} c_k(a,b)\,P_k(\xi_n; a, b)}{\prod_{j=0}^{n-1} (\xi_n - \xi_j)}, \qquad 1 \leq n \leq N.
\end{equation}
Moreover, when $p = q$, the orbit points simplify to $\xi_k = q^k \xi_0$ with $\xi_0 = -\omega a - \omega^2 b$, and the expansion takes the closed differential form
\begin{equation}
f(x) = \sum_{n=0}^{N} \frac{\big({}_\omega D_{q,q}^n f\big)(q^n \xi_0)}{{}_\omega[n]_{q,q}!}\,x^n\,{}_\omega\Big(\Big(\frac{a}{x}, \frac{b}{x}\Big); (q,q)\Big)_n.
\end{equation}
\end{theorem}

\begin{proof}
Expanding $f(x) = \sum_{k=0}^{N} c_k(a,b) P_k(x; a, b)$ and evaluating at $x = \xi_n$ eliminates all terms with $k > n$ by Lemma~1, yielding
\[
f(\xi_n) = \sum_{k=0}^{n-1} c_k(a,b) P_k(\xi_n; a, b) + c_n(a,b) \prod_{j=0}^{n-1} (\xi_n - \xi_j).
\]
Since the $\xi_j$ are distinct, dividing by $\prod_{j=0}^{n-1}(\xi_n - \xi_j) \neq 0$ yields the recursive formula. When $p = q$, we have $P_n(x; a, b) = \prod_{k=0}^{n-1}(x - q^k \xi_0)$, which satisfies ${}_\omega D_{q,q} P_n(x; a, b) = {}_\omega[n]_{q,q} P_{n-1}(x; qa, qb)$. Applying ${}_\omega D_{q,q}^m$ inductively and evaluating at $x = q^m \xi_0$ isolates the $n = m$ term ${}_\omega[m]_{q,q}!\,c_m(a,b)$, establishing the differential formula.
\end{proof}

\subsection{Illustrative Examples}

\begin{example}[Two-Point Expansion of Monomials $f(x) = x^N$]
Consider the monomial $f(x) = x^N$ ($N \geq 1$). Since the $n$-th divided difference of $x^N$ at the nodes $\xi_0, \dots, \xi_n$ is the complete homogeneous symmetric polynomial
\[
h_{N-n}(\xi_0, \dots, \xi_n) = \sum_{0 \leq i_1 \leq \dots \leq i_{N-n} \leq n} \xi_{i_1} \cdots \xi_{i_{N-n}}, \qquad h_0 = 1,
\]
Theorem~\ref{theo_two-center} gives the general two-center $(p,q)$-$\omega$-binomial identity
\begin{equation}
x^N = \sum_{n=0}^{N} h_{N-n}(\xi_0, \dots, \xi_n)\,x^n\,{}_\omega\Big(\Big(\frac{a}{x}, \frac{b}{x}\Big); (p,q)\Big)_n.
\end{equation}
In particular, for $N = 2$ and $N = 3$, this yields:
\begin{align}
x^2 &= \xi_0^2 + (\xi_0 + \xi_1)(x + \omega a + \omega^2 b) + (x + \omega a + \omega^2 b)(x + \omega p a + \omega^2 q b), \\
x^3 &= \xi_0^3 + (\xi_0^2 + \xi_0\xi_1 + \xi_1^2)\,P_1(x; a, b) + (\xi_0 + \xi_1 + \xi_2)\,P_2(x; a, b) + P_3(x; a, b),
\end{align}
where $\xi_k = -\omega p^k a - \omega^2 q^k b$.
\end{example}

\begin{example}[Single $\omega$-Rotated Center and Classical Limit]
Setting $b = 0$ in Example~1 collapses the orbit points to $\xi_k = -\omega p^k a$, reducing the two-point polynomial to the $\omega$-rotated $p$-shifted factorial $P_n(x; a, 0) = \prod_{k=0}^{n-1}(x + \omega p^k a)$. For $f(x) = x^2$, we obtain
\[
x^2 = \omega^2 a^2 - \omega(1 + p)a\,(x + \omega a) + (x + \omega a)(x + \omega p a).
\]
On the other hand, taking the diagonal center $a = b = 1$ gives $\xi_0 = 1$, $\xi_1 = -\omega p - \omega^2 q$, and
\[
x^2 = 1 + (1 - \omega p - \omega^2 q)(x - 1) + (x - 1)(x + \omega p + \omega^2 q).
\]
Taking the limit $(p,q) \to (1,1)$ uses $1 + \omega + \omega^2 = 0$ to give $\xi_1 \to 1$, recovering the classical Taylor expansion $x^2 = 1 + 2(x - 1) + (x - 1)^2$.
\end{example}

\begin{example}[Two-Point $(q,q)$-$\omega$-Taylor Expansion of the $\omega$-Exponential]
When $p = q$, notice that
\[
{}_\omega[n]_{q,q} = \frac{1 + (\omega + \omega^2)q^n}{1 + (\omega + \omega^2)q} = \frac{1 - q^n}{1 - q} = [n]_q,
\]
so ${}_\omega e_{q,q}(\lambda x) = e_q(\lambda x)$ coincides with Jackson's $q$-exponential, which satisfies ${}_\omega D_{q,q}^n\,{}_\omega e_{q,q}(\lambda x) = \lambda^n\,{}_\omega e_{q,q}(\lambda x)$. Applying the differential form of Theorem~\ref{theo_two-center} around two centers $(a, b) \in \mathbb{C}^2$ with $\xi_0 = -\omega a - \omega^2 b$ yields the two-center expansion
\begin{equation}
{}_\omega e_{q,q}(\lambda x) = \sum_{n=0}^{\infty} \frac{\lambda^n\,{}_\omega e_{q,q}\big(\lambda q^n(-\omega a - \omega^2 b)\big)}{{}_\omega[n]_{q,q}!}\,x^n\,{}_\omega\Big(\Big(\frac{a}{x}, \frac{b}{x}\Big); (q,q)\Big)_n,
\end{equation}
valid for $|x| < \big(|\lambda| |1-q|\big)^{-1}$ when $|q| < 1$.
\end{example}

\begin{example}[Explicit Numerical Polynomial Expansion]
Let $(p, q) = (2, 3)$, $(a, b) = (1, 0)$, and consider $f(x) = x^2 + x + 1$. The orbit points are $\xi_k = -\omega 2^k$, so $\xi_0 = -\omega$, $\xi_1 = -2\omega$, and $\xi_2 = -4\omega$. Computing the coefficients via Theorem~\ref{theo_two-center} gives:
\begin{align*}
c_0(1,0) &= f(-\omega) = \omega^2 - \omega + 1 = -2\omega, \\
c_1(1,0) &= \frac{f(-2\omega) - f(-\omega)}{-2\omega - (-\omega)} = \frac{(4\omega^2 - 2\omega + 1) - (-2\omega)}{-\omega} = \frac{4\omega^2 + 1}{-\omega} = -4\omega - \omega^2 = 1 - 3\omega, \\
c_2(1,0) &= \frac{f(-4\omega) - c_0(1,0) - c_1(1,0)(-4\omega + \omega)}{(-4\omega + \omega)(-4\omega + 2\omega)} = \frac{(16\omega^2 - 4\omega + 1) + 2\omega + 3\omega(1 - 3\omega)}{6\omega^2} = 1.
\end{align*}
Thus, $x^2 + x + 1$ admits the exact $(2,3)$-$\omega$-Taylor representation
\[
x^2 + x + 1 = -2\omega + (1 - 3\omega)(x + \omega) + (x + \omega)(x + 2\omega).
\]
\end{example}

\subsection{Remainder Formulas for the Two-Point $(p,q)$-$\omega$-Taylor Expansion}

For a general function $f$ (not necessarily a polynomial), truncating the two-center expansion at order $N$ yields
\begin{equation}
f(x) = \sum_{n=0}^{N} c_n(a,b)\,x^n\,{}_\omega\Big(\Big(\frac{a}{x}, \frac{b}{x}\Big); (p,q)\Big)_n + R_N(x; a, b),
\end{equation}
where $R_N(x; a, b)$ denotes the $(p,q)$-$\omega$-Taylor remainder.

\begin{theorem}[Remainder Formulas for Two-Point $\omega$-Taylor Approximation]
Let $a, b \in \mathbb{C}$ be such that the orbit points $\xi_k = -\omega p^k a - \omega^2 q^k b$ ($k = 0, 1, \dots, N$) are pairwise distinct, and assume $x \notin \{\xi_0, \dots, \xi_N\}$.
\begin{enumerate}
    \item \textbf{Divided-difference remainder:} For any function $f$ defined on $\{\xi_0, \dots, \xi_N, x\}$,
    \begin{equation}
    R_N(x; a, b) = f[\xi_0, \xi_1, \dots, \xi_N, x]\,x^{N+1}\,{}_\omega\Big(\Big(\frac{a}{x}, \frac{b}{x}\Big); (p,q)\Big)_{N+1},
    \end{equation}
    where $f[\xi_0, \dots, \xi_N, x]$ is the $(N+1)$-th divided difference of $f$.
    \item \textbf{Analytic error bound:} If $f$ is $(N+1)$-times continuously differentiable on the convex hull $\Omega_N(x)$ of $\{\xi_0, \dots, \xi_N, x\}$, then
    \begin{equation}
    \big|R_N(x; a, b)\big| \leq \frac{1}{(N+1)!}\left(\sup_{z \in \Omega_N(x)} \big|f^{(N+1)}(z)\big|\right) \prod_{k=0}^{N} \big|x + \omega p^k a + \omega^2 q^k b\big|.
    \end{equation}
    \item \textbf{Closed $\omega$-Jackson integral remainder for $p = q$:} When $p = q$ with $|q| < 1$, we have $\xi_k = q^k \xi_0$ ($\xi_0 = -\omega a - \omega^2 b$) and $c_n(a,b) = \frac{({}_\omega D_{q,q}^n f)(\xi_0)}{{}_\omega[n]_{q,q}!}$. If $f$ admits $N+1$ bounded $\omega$-derivatives, the remainder takes the exact $\omega$-integral form
    \begin{equation}
    R_N(x; a, b) = \frac{1}{{}_\omega[N]_{q,q}!} \int_{\xi_0}^{x} \big({}_\omega D_{q,q}^{N+1} f\big)(t)\,P_N(x; qt, qt)\,{}_\omega d_{q,q}t,
    \end{equation}
    where $P_N(x; qt, qt) = \prod_{k=1}^{N}(x - q^k t)$.
\end{enumerate}
\end{theorem}

\begin{proof}
For (1), by the Newton interpolation identity on the distinct nodes $\{\xi_0, \dots, \xi_N, x\}$, we have $f(x) - \sum_{n=0}^{N} f[\xi_0, \dots, \xi_n] P_n(x; a, b) = f[\xi_0, \dots, \xi_N, x] P_{N+1}(x; a, b)$, and homogenizing $P_{N+1}(x; a, b)$ gives the result. Item (2) follows immediately from the classical Hermite--Genocchi bound $|f[\xi_0, \dots, \xi_N, x]| \leq \frac{1}{(N+1)!}\sup_{z \in \Omega_N(x)} |f^{(N+1)}(z)|$.

For (3), note that when $p = q$, ${}_\omega D_{q,q} = D_q$ satisfies $D_q\big(u(t)v(t)\big) = (D_q u)(t)\,v(qt) + u(t)\,(D_q v)(t)$. Setting $u(t) = ({}_\omega D_{q,q}^N f)(t)$ and $v_N(t) = P_N(x; t, t) = \prod_{k=0}^{N-1}(x - q^k t)$, a direct calculation gives
\[
{}_\omega D_{q,q,t}\,v_N(t) = \frac{v_N(t) - v_N(qt)}{(1-q)t} = \frac{(x-t) - (x - q^N t)}{(1-q)t} \prod_{k=1}^{N-1}(x - q^k t) = -{}_\omega[N]_{q,q}\,P_{N-1}(x; qt, qt).
\]
Integrating $D_{q,t}\big(u(t)v_N(t)\big)$ from $t = \xi_0$ to $t = x$ via the Fundamental Theorem of $\omega$-Calculus yields
\begin{multline*}
u(x)v_N(x) - u(\xi_0)v_N(\xi_0)\\ = \int_{\xi_0}^{x} \big({}_\omega D_{q,q}^{N+1} f\big)(t)\,P_N(x; qt, qt)\,{}_\omega d_{q,q}t - {}_\omega[N]_{q,q} \int_{\xi_0}^{x} \big({}_\omega D_{q,q}^N f\big)(t)\,P_{N-1}(x; qt, qt)\,{}_\omega d_{q,q}t.
\end{multline*}
Since $v_N(x) = P_N(x; x, x) = 0$ and $v_N(\xi_0) = P_N(x; a, b)$, dividing by ${}_\omega[N]_{q,q}!$ yields the recurrence $R_{N-1}(x; a, b) - R_N(x; a, b) = \frac{({}_\omega D_{q,q}^N f)(\xi_0)}{{}_\omega[N]_{q,q}!} P_N(x; a, b)$. Since $R_0(x; a, b) = \int_{\xi_0}^{x} ({}_\omega D_{q,q} f)(t)\,{}_\omega d_{q,q}t = f(x) - f(\xi_0)$, induction on $N$ establishes (3).
\end{proof}

\section{Geometric Structure of the $(p,q)$-$\omega$-Calculus}

Unlike classical $q$-calculus, which operates along one-dimensional geometric rays $\{q^k a\}_{k \geq 0}$, the $(p,q)$-$\omega$-calculus possesses an intrinsic two-dimensional complex geometry governed by the cyclic group $\mathbb{Z}_3 = \{1, \omega, \omega^2\}$.

\begin{enumerate}
    \item \textbf{Admissible Parameter Domain and the Convergence Ellipse:}
    The normalization condition $1 + \omega p + \omega^2 q \neq 0$ removes only the complex line $q = -\omega - \omega^2 p$ from $\mathbb{C}^2$. Notably, the diagonal $p = q$ intersects this singular locus solely at $(p,q) = (1,1)$, so the entire punctured diagonal $\{p = q \neq 1\}$ is geometrically admissible without taking limits. Furthermore, the convergence condition $|p + \omega q| < 1$ for the definite $\omega$-Jackson integral is equivalent to $|q + \omega^2 p| < 1$, meaning that $q$ lies inside the open unit disk $D(-\omega^2 p, 1) \subset \mathbb{C}$. For real parameters $(p,q) \in \mathbb{R}^2$, this condition becomes
    \begin{equation}
    p^2 - pq + q^2 < 1,
    \end{equation}
    which describes the interior of a tilted ellipse in the $(p,q)$-plane (with semi-axes $\sqrt{2}$ along $p = q$ and $\sqrt{2/3}$ along $p = -q$).

    \item \textbf{Triangular Stencil of the $\omega$-Differential Operator:} For any $x \in \mathbb{C}^\times$, the operator ${}_\omega D_{p,q}f(x)$ samples $f$ at the three vertices of the scaled triangle
\begin{equation}
\Delta_{p,q}(x) := \operatorname{conv}\{x, px, qx\} = x \cdot \operatorname{conv}\{1, p, q\},
\end{equation}
where $\operatorname{conv}(\cdot)$ denotes the convex hull in $\mathbb{C}$. Whereas $D_q$ measures differences along a radial segment $[qx, x]$ and $D_{p,q}$ measures differences along a secant $[qx, px]$ detached from $x$, ${}_\omega D_{p,q}$ measures the cyclotomic asymmetry across all three vertices of $\Delta_{p,q}(x)$.

    \item \textbf{Equilateral Triangle Geometry of the Two-Center $\omega$-Taylor Nodes:}
    Recall that three complex numbers $z_1, z_2, z_3 \in \mathbb{C}$ form the vertices of a positively oriented equilateral triangle if and only if $z_1 + \omega z_2 + \omega^2 z_3 = 0$. By Definition~\ref{def_two-center} and Theorem~\ref{theo_two-center}, the $k$-th interpolation node $\xi_k(a,b) = -\omega p^k a - \omega^2 q^k b$ satisfies
    \begin{equation}
    \xi_k(a,b) + \omega (p^k a) + \omega^2 (q^k b) = 0, \qquad k \geq 0.
    \end{equation}
    Geometrically, for each $k \geq 0$, the node $\xi_k(a,b)$ is the unique third vertex completing a positively oriented equilateral triangle with the dilated centers $p^k a$ and $q^k b$. As $k$ increases (for $|p|, |q| < 1$), the family of equilateral triangles $\triangle\big(\xi_k(a,b), p^k a, q^k b\big)$ contracts and rotates simultaneously, tracing a self-similar spiral trajectory in $\mathbb{C}$ converging to the origin.

    \item \textbf{Two-Dimensional Contracting Lattice of the $\omega$-Jackson Integral:}
    The definite integral $\int_0^a f(x)\,{}_\omega d_{p,q}x$ evaluates $f$ on the two-parameter multiplicative lattice
    \begin{equation}
    \Lambda_{p,q}(a) := \big\{ p^{n-k} q^k a : n \in \mathbb{N}_0,\ 0 \leq k \leq n \big\}.
    \end{equation}
    At each level $n$, the $n+1$ nodes $\{p^n a, p^{n-1}qa, \dots, q^n a\}$ form a geometric progression interpolating between the extremal spirals $\{p^n a\}$ and $\{q^n a\}$, filling a discrete logarithmic spiral sector in $\mathbb{C}$.
\end{enumerate}

\section{Concluding Remarks}

In this paper, we have developed a third-order \((p,q)\)-\(\omega \)-calculus governed by the primitive cube roots of unity \(\{1, \omega, \omega^2\}\). Within the spectral framework of linear recurrence calculi \cite{OrozcoSpectral2026}, this construction occupies a distinct structural position compared to rigid, parameter-free third-order calculi such as those associated with Padovan-type sequences \cite{OrozcoSpectral2026, OrozcoPadovan2026}.

While Padovan-type calculi arise from an irreducible cubic characteristic polynomial (\(t^3 - t - 1\)) with Galois group \(S_{3}\), asymmetric algebraic Binet weights, no classical differential limit, and an irreducible Leibniz defect that never vanishes on nonconstant monomials, the \((p,q)\)-\(\omega \)-calculus is a parametric, cyclotomic deformation. Its characteristic polynomial splits completely as \((t-1)(t-p)(t-q)\) with \(\mathbb{Z}_{3}\)-symmetric Binet weights \(C^{-1}(1, \omega, \omega^2)\). This structure allows a non-singular reduction to Jackson's \(q\)-calculus along \(p = q\), recovers ordinary differentiation as \((p,q) \to (1,1)\), yields a triad of \(\omega \)-exponential functions solving three proportional-delay multi-pantograph equations, supports a convergent definite \(\omega \)-Jackson integral on contracting two-dimensional lattices, and enables two-center \((a,b)\) Taylor expansions along cyclotomic spiral orbits in \(\mathbb{C}\).
Several natural directions remain open for future investigation:
\begin{enumerate}
\item \(\textbf{Higher-order\ cyclotomic\ calculi:}\) Extending the present construction to primitive \(k\)-th roots of unity \(\zeta_k = e^{2\pi i/k}\) with \((k-1)\) deformation parameters \((q_1, \dots, q_{k-1})\), yielding \(k\)-tuples of exponential functions, order-\(k\) Olivier trigonometric systems, and \((k-1)\)-center Taylor expansions.
\item \textbf{Special functions and \(\omega \)-Gamma theory:} Developing the \((p,q)\)-\(\omega \)-Gamma and \((p,q)\)-\(\omega \)-Beta functions via the definite \(\omega \)-Jackson integral established in Section~7, together with their functional equations and product representations.
\item \(\textbf{Appell\ and\ orthogonal\ polynomial\ families:}\) Constructing and classifying the \((p,q)\)-\(\omega \)-Appell polynomial sequences associated with the operator \({}_{\omega }D_{p,q}\) and exploring their connection with deformed Fibonacci and generalized tribonacci polynomials.
\end{enumerate}

\end{document}